\documentclass[11pt,reqno,a4paper]{amsart}
\usepackage[T1]{fontenc}
\usepackage{lmodern}
\usepackage{amsmath,amssymb}
\usepackage[margin=29mm,headheight=14pt]{geometry}
\usepackage[hidelinks,bookmarksnumbered]{hyperref}
\hypersetup{pdftitle={Effective non-vanishing for quasi-smooth weighted complete intersections},
  pdfauthor={Puyang Yu}}

\newtheorem{theorem}{Theorem}[section]
\newtheorem{conjecture}[theorem]{Conjecture}
\newtheorem{proposition}[theorem]{Proposition}
\newtheorem{lemma}[theorem]{Lemma}
\newtheorem{corollary}[theorem]{Corollary}
\theoremstyle{definition}
\newtheorem{definition}[theorem]{Definition}
\newtheorem{example}[theorem]{Example}
\theoremstyle{remark}
\newtheorem{remark}[theorem]{Remark}
\numberwithin{equation}{section}
\DeclareMathOperator{\Spec}{Spec}
\DeclareMathOperator{\Proj}{Proj}
\DeclareMathOperator{\Pic}{Pic}
\DeclareMathOperator{\Sing}{Sing}
\DeclareMathOperator{\codim}{codim}
\newcommand{\C}{\mathbb C}
\newcommand{\Z}{\mathbb Z}
\newcommand{\R}{\mathbb R}
\newcommand{\PP}{\mathbb P}
\newcommand{\OO}{\mathcal O}
\newcommand{\EE}{\mathcal E}
\newcommand{\mm}{\mathfrak m}
\newcommand{\Gm}{\mathbb G_m}
\newcommand{\sg}[1]{\langle #1\rangle}
\newcommand{\wt}{\overline n}
\newcommand{\dg}{\overline c^{\, +}}
\allowdisplaybreaks[2]
\title[Effective non-vanishing for quasi-smooth WCIs]
{Effective non-vanishing for quasi-smooth weighted complete intersections}
\author{Puyang Yu}
\address{School of Mathematical Sciences, Xiamen University, Xiamen, 361005, China}
\email{ypy1997@xmu.edu.cn}
\date{}

\begin{document}

\begin{abstract}
We prove the Ambro--Kawamata effective non-vanishing conjecture for
quasi-smooth weighted complete intersections of arbitrary codimension,
with an effective boundary. For an $h$-regular pair with more weights
than degrees and no weight dividing $h$, we show that the amplitude
bounds the largest multiple of $h$ missing from the weight semigroup,
provided that every degree belongs to this semigroup. 
\end{abstract}

\keywords{weighted complete intersection, non-vanishing, Frobenius number}

\maketitle
\tableofcontents

\section{Introduction}\label{sec:intro}

We work over $\C$. We consider the following effective non-vanishing
conjecture of Ambro \cite[Section~4]{Ambro} and Kawamata
\cite[Conjecture~2.1]{Kawamata}.

\begin{conjecture}\label{conj:AK}
Let $(X,B)$ be a projective klt pair, where $B$ is an effective
$\R$-divisor, and let $D$ be a nef Cartier divisor on $X$. If
$D-(K_X+B)$ is nef and big, then
\[
                         H^0(X,\OO_X(D))\ne 0.
\]
\end{conjecture}

Under these assumptions, the base point free theorem implies that
$|mD|$ is base point free for all sufficiently large integers $m$.
The question is whether $|D|$ itself is nonempty. By
Kawamata--Viehweg vanishing we have
\[
             h^0(X,\OO_X(D))=\chi(X,\OO_X(D)).
\]
Thus the question amounts to the positivity of this Euler characteristic.

Ambro \cite{Ambro} raised the question in his study of ladders on
Fano varieties. In dimension $n\ge3$, he proved non-vanishing when
$-(K_X+B)\sim_{\mathbb Q} rD$ for some rational number $r>n-3$
(see also \cite[Theorem~5.1]{Kawamata}).
Kawamata \cite[Theorem~3.1 and Proposition~4.1]{Kawamata} proved
Conjecture~\ref{conj:AK} when the numerical dimension of $D$ is at
most two, and also when $B=0$ and $X$ is a minimal threefold with
canonical singularities.

For irregular varieties, a different approach uses the Albanese
morphism. Pareschi and Popa \cite[Theorem~5.8]{PP} proved that
$|K_X+A|\ne\emptyset$ for a nef and big line bundle $A$ on a smooth
projective variety of maximal Albanese dimension. Using the
Fourier--Mukai transform, Xie \cite[Theorem~3 and Corollaries~4 and~5]{Xie}
reduced the conjecture for irregular varieties to lower dimensions
and proved it for irregular threefolds and for varieties of maximal
Albanese dimension.

Suppose that $X$ is smooth and $B=0$. Writing $D=K_X+A$, we recover
Ionescu's conjecture when $A$ is ample \cite[Conjecture~1.1]{BH}.
In dimension three, Broustet and H\"oring \cite{BH} treated this
case when either $K_X$ or $-K_X$ is pseudo-effective. H\"oring
\cite[Theorem~1.5]{Hoering} subsequently proved non-vanishing for
all smooth projective threefolds with $A$ nef and big and $K_X+A$ nef.
For projective hyperk\"ahler manifolds, Cao and Jiang \cite{CJ}
proved non-vanishing for nef and big line bundles in dimension at
most six. By proving the positivity of the coefficients of the
Riemann--Roch polynomial, Jiang \cite[Corollary~5.3]{Jiang} obtained
the bound $h^0(X,L)\ge n+2$ for every nef and big line bundle $L$
on a projective hyperk\"ahler manifold of dimension $2n$.

Recently Ajit \cite[Theorems~1 and~2]{Ajit} gave counterexamples
to Conjecture~\ref{conj:AK} in dimension four with $B=0$. In the
first example $X$ has terminal singularities and both $D$ and
$D-K_X$ are ample. In the second example $X$ is smooth, $D$ is
semiample and big, and $D-K_X$ is base point free and big.

For weighted complete intersections, consider an ample Cartier divisor
$H$ on $X$ such that $H-K_X$ is ample. Suppose that
$X=X_{d_1,\ldots,d_c}\subseteq\PP(a_0,\ldots,a_n)$ is well formed
and quasi-smooth, has positive dimension and satisfies $d_j\ne a_i$
for all $i,j$. Pizzato, Sano and Tasin \cite[Theorems~1.2 and~1.3]{PST}
proved that $|H|\ne\emptyset$ in the Fano and Calabi--Yau cases and
for hypersurfaces. Jiang and Yu \cite{JY} proved this in codimension
two, and Passantino \cite[Theorem~1.2]{Passantino} extended the result
to codimension three. For smooth well-formed weighted complete
intersections, Przyjalkowski \cite[Corollary~5.3]{PrzHodge} proved
Conjecture~\ref{conj:AK} in arbitrary codimension. More recently,
Yu \cite[Theorem~1.2]{YuAmplitude} proved that $|H|\ne\emptyset$ for
well-formed quasi-smooth weighted complete intersections with
$d_j\ne a_i$ for all $i,j$ and amplitude
$\sum_j d_j-\sum_i a_i\in\{1,2,3\}$.

In this paper we prove Conjecture~\ref{conj:AK} for quasi-smooth
weighted complete intersections of arbitrary dimension and codimension.

\begin{theorem}\label{thm:main}
Let $X$ be a quasi-smooth weighted complete intersection. Let $B$ be an
effective $\R$-divisor on $X$ such that $(X,B)$ is klt, and let $D$ be
a nef Cartier divisor on $X$. If $D-(K_X+B)$ is nef and big, then
\[
                         H^0(X,\OO_X(D))\ne 0.
\]
\end{theorem}

In particular, if $H$ is an ample Cartier divisor on $X$ such that
$H-K_X$ is ample, then $|H|\ne\emptyset$. Indeed, a quasi-smooth
weighted complete intersection has quotient singularities and hence
$(X,0)$ is klt. Locally, one sets a nonzero coordinate equal to one
on the punctured cone and takes the quotient of the resulting smooth
slice by a finite cyclic group.

The arithmetic approach of Pizzato, Sano and Tasin \cite{PST} and
Passantino \cite{Passantino} starts from the following observation.
A monomial of weighted degree $h$ exists if and only if $h$ belongs
to the semigroup generated by the weights. In the quasi-smooth case
one must also take into account which twists are Cartier. We recall
the resulting numerical problem.
Given two indexed lists of positive integers, called degrees and weights,
\[
             (d;a)=(d_1,\ldots,d_c;a_0,\ldots,a_n),
\]
write
\[
   \delta(d;a)=\sum_{j=1}^c d_j-\sum_{i=0}^n a_i,\qquad
   \sg{a}=\left\{\sum_{i=0}^n u_i a_i\ \middle|\ u_i\in\Z_{\ge 0}\right\}.
\]
For a positive integer $h$, the pair is $h$-regular if every positive
integer $q$ not dividing $h$ divides at least as many degrees as
weights, counted with multiplicity. If $n\ge c$, this implies
$\gcd(a_0,\ldots,a_n)\mid h$. In this case we denote by $F^h(a)$ the
largest multiple of $h$ outside $\sg{a}$.

\begin{theorem}\label{thm:numerical}
Let $(d;a)$ be an $h$-regular pair with $n\ge c$ and $a_i\nmid h$
for every $i$. Suppose that
\begin{equation}\label{eq:semigroup}
                  d_j\in\sg{a_0,\ldots,a_n}
                  \quad\text{for }1\le j\le c.
\end{equation}
Then
\[
                  \delta(d;a)\ge F^h(a_0,\ldots,a_n).
\]
\end{theorem}

For $h=1$, Pizzato, Sano and Tasin \cite[Conjecture~4.8]{PST}
conjectured this inequality under the assumption that $d_j\ne a_i$
for all $i,j$, without requiring \eqref{eq:semigroup}. Passantino
\cite[Conjecture~3.6 and Theorem~1.4]{Passantino} formulated the
conjecture for arbitrary $h$ and proved it for $c\le3$.
Theorem~\ref{thm:numerical} leaves the general numerical conjecture
without \eqref{eq:semigroup} open. For a weighted complete intersection,
each defining polynomial contains a monomial, so its degree satisfies
\eqref{eq:semigroup}.

We explain the proof. For a regular pair with all entries greater
than one, the only possible finite pole of
\begin{equation}\label{eq:Hintro}
          \frac{\prod_{j=1}^c(1-t^{d_j})}
               {\prod_{i=0}^n(1-t^{a_i})}
\end{equation}
is at $1$. If $n\ge c$, the coefficients in nonnegative degrees
greater than the amplitude are positive. For $n>c$ and
$\delta(d;a)>0$ this follows from Przyjalkowski
\cite[Lemmas~3.1 and~4.1]{PrzHodge}. Our coefficient calculation
also covers the simple pole at $1$ when $n=c$ and yields
$\delta(d;a)\ge1$ under the above hypotheses.

For an $h$-regular pair, other roots of unity may be poles. The two
usual operations at a prime $p\mid h$ are to divide all entries divisible
by $p$ by $p$, or to retain only those entries and divide them by $p$.
The second operation can leave as many degrees as weights, and neither
operation need preserve \eqref{eq:semigroup}. We therefore consider the
semigroup $\sg{a,d}$ and require only that some positive integer divide
more weights than degrees. If all such integers are divisible by $p$
exactly once, a third operation moves each of them from $pu$ to $u$
and preserves $\sg{a,d}$. These three operations suffice for induction
on $h$.

In Section~\ref{sec:pairs} we give the preliminary definitions. We
treat the regular case in Section~\ref{sec:regular} and prove
Theorem~\ref{thm:numerical} in Section~\ref{sec:reduction}. In
Section~\ref{sec:geometry} we prove Theorem~\ref{thm:main}, including
the reduction to a well-formed presentation.

\section{Preliminaries}\label{sec:pairs}

\subsection{Semigroups and Frobenius numbers}

For a list $W$ of positive integers, write $\sg{W}$ for the additive
semigroup generated by its entries, including zero. We put
$\sg{\emptyset}=\{0\}$. For a nonempty list $W=(w_1,\ldots,w_r)$,
we write $\gcd(W)=\gcd(w_1,\ldots,w_r)$ for the greatest common
divisor of its entries.

The semigroup $\sg{W}$ then contains all sufficiently large multiples
of $\gcd(W)$. Indeed, its image in the finite group $\Z/w_1\Z$ is a
subgroup and hence, by B\'ezout's identity, equals the image of
$\gcd(W)\Z$. Choose a representative in $\sg{W}$ of each such residue
class and add nonnegative multiples of $w_1$.

\begin{definition}\label{def:F}
Let $W$ be a list of positive integers and let $h$ be a positive
integer. If $W\ne\emptyset$ and $\gcd(W)\mid h$, we define the
$h$-Frobenius number of $W$ by
\[
                     F^h(W)=\max\bigl(h\Z\setminus\sg{W}\bigr).
\]
In particular, $F^h(W)=-h$ if $h\in\sg{W}$. We write $F(W)=F^1(W)$
when $\gcd(W)=1$.
\end{definition}

We will use the following observation. Let $e,h'$ be positive integers
and set $h=eh'$. If $e\sg{W'}\subseteq\sg{W}$, then
\begin{equation}\label{eq:lift}
                         F^h(W)\le e F^{h'}(W')
\end{equation}
whenever both sides are defined. In fact, if $m\in h\Z$ and
$m\notin\sg{W}$, then $m/e\in h'\Z\setminus\sg{W'}$.

\subsection{Regularity}

Let $d=(d_1,\ldots,d_c)$ and $a=(a_0,\ldots,a_n)$ be lists of positive
integers. We allow either list to be empty, with $c=0$ or $n=-1$,
respectively. Set $\wt=\{0,\ldots,n\}$ and $\dg=\{1,\ldots,c\}$.
For a nonempty set $I\subseteq\wt$, put $a_I=\gcd(a_i:i\in I)$.

\begin{definition}\label{def:regular}
Let $h$ be a positive integer. A pair
$(d;a)=(d_1,\ldots,d_c;a_0,\ldots,a_n)$ is \emph{$h$-regular} if,
for every nonempty subset $I\subseteq\wt$, either $a_I\mid h$ or
$a_I$ divides $d_j$ for at least $|I|$ distinct indices $j$. We say
that the pair is \emph{regular} if it is $1$-regular.
\end{definition}

For each positive integer $q$, set
\[
\begin{aligned}
 I_q&=\{i\in\wt:q\mid a_i\}, & r(q)&=|I_q|,\\
 J_q&=\{j\in\dg:q\mid d_j\}, & s(q)&=|J_q|.
\end{aligned}
\]
We write $a(q)=(a_i)_{i\in I_q}$ and $d(q)=(d_j)_{j\in J_q}$. We
allow empty sublists, and all unions of lists below are disjoint
unions of their index sets. Put
\begin{equation}\label{eq:Bq}
 B_q=\sum_{j\in\dg\setminus J_q}d_j-\sum_{i\in\wt\setminus I_q}a_i
     =\delta(d;a)-\delta(d(q);a(q)).
\end{equation}
We call $q$ \emph{deficient} if $r(q)>s(q)$, and write
\[
              \EE(d;a)=\{q\in\Z_{>0}:r(q)>s(q)\}.
\]

\begin{lemma}\label{lem:regular}
A pair $(d;a)$ is $h$-regular if and only if every element of
$\EE(d;a)$ divides $h$. If it is $h$-regular and
$\EE(d;a)\ne\emptyset$, then the weight list is nonempty and
$\gcd(a)\mid h$.
\end{lemma}

\begin{proof}
Suppose that the pair is $h$-regular. If $q\nmid h$ and
$I_q\ne\emptyset$, then $q\mid a_{I_q}$, so $a_{I_q}\nmid h$.
At least $|I_q|$ degrees are divisible by $a_{I_q}$ and hence by $q$.
Conversely, if $a_I\nmid h$, then $s(a_I)\ge r(a_I)\ge |I|$.

For the last assertion take $q\in\EE(d;a)$. Since $I_q$ is nonempty,
$g=a_{I_q}$ is defined. We have $I_g=I_q$ and $J_g\subseteq J_q$.
Thus $g$ is deficient, and $\gcd(a)\mid g\mid h$.
\end{proof}

In particular $1\in\EE(d;a)$ if and only if $n\ge c$. A deficient
integer can exist even when $n<c$. We shall use the notation
\[
       \sg{a,d}=\sg{a_0,\ldots,a_n,d_1,\ldots,d_c},
       \qquad F^h(a,d)=\max\bigl(h\Z\setminus\sg{a,d}\bigr).
\]
The latter is defined under the hypotheses of the last assertion of
Lemma~\ref{lem:regular}, since $\gcd(a,d)\mid\gcd(a)$.

\section{The regular case}\label{sec:regular}

We first give the coefficient calculation. For a formal power series
$H(t)$, denote its coefficient of degree $m$ by $[t^m]H(t)$.

\begin{lemma}\label{lem:coeff}
Let $Q(t)\in\R[t]$ be a monic polynomial of degree $D$, with $Q(0)=1$.
Assume that every root of $Q$ has absolute value one and that
$Q(1)\ne0$. Let $\rho$ be a positive integer. For every integer
$m\ge0$ with $m>D-\rho$, we have
\begin{equation}\label{eq:coeff}
 [t^m]\frac{Q(t)}{(1-t)^\rho}
  =[x^{\rho-1}](1+x)^{m+\rho-1-D}Q(1+x)>0.
\end{equation}
\end{lemma}

\begin{proof}
The nonreal roots occur in conjugate pairs and the only possible
real root is $-1$. Thus $t^D Q(t^{-1})=Q(t)$. Write
$Q(t)=\sum_{i=0}^D q_i t^i$. Since $m+\rho-1\ge D$, we obtain
\[
\begin{aligned}
 \relax[t^m]\frac{Q(t)}{(1-t)^\rho}
 &=\sum_{i=0}^D q_i\binom{m+\rho-1-i}{\rho-1}\\
 &=[x^{\rho-1}](1+x)^{m+\rho-1}
                         Q\bigl((1+x)^{-1}\bigr)\\
 &=[x^{\rho-1}](1+x)^{m+\rho-1-D}Q(1+x).
\end{aligned}
\]
Here the terms with $i>m$ vanish, since their upper binomial indices
are nonnegative and less than $\rho-1$.

A conjugate pair $e^{\pm\sqrt{-1}\theta}$ contributes to $Q(1+x)$
the factor
\[
              x^2+2(1-\cos\theta)x+2(1-\cos\theta),
\]
and a root $-1$ contributes $2+x$. Each factor has strictly positive
coefficients in every degree from zero to its degree. The same holds
for $(1+x)^{m+\rho-1-D}Q(1+x)$, whose degree is $m+\rho-1\ge\rho-1$.
\end{proof}

\begin{proposition}\label{prop:regular}
Let $(d;a)$ be a regular pair with $n\ge c$, and assume that all
weights and degrees are greater than one. Then
\[
                         \delta(d;a)\ge F(a,d).
\]
\end{proposition}

\begin{proof}
Set $\rho=n+1-c$ and $\delta=\delta(d;a)$. Let $H(t)$ be the rational
function in \eqref{eq:Hintro}. Denoting by $\Phi_q(t)$ the $q$-th
cyclotomic polynomial, we have
\begin{equation}\label{eq:cyclo}
 Q(t):=(1-t)^\rho H(t)=
                  \prod_{q>1}\Phi_q(t)^{s(q)-r(q)}.
\end{equation}
All exponents are nonnegative by Lemma~\ref{lem:regular}, and only
finitely many are nonzero. Therefore $Q$ satisfies the assumptions of
Lemma~\ref{lem:coeff}, and $\deg Q=\delta+\rho$. It follows that
\[
                    [t^m]H(t)>0\qquad(m\ge0,\ m>\delta).
\]
On the other hand, in the expansion
\[
 H(t)=\prod_{j=1}^c(1-t^{d_j})
          \prod_{i=0}^n\left(\sum_{v\ge0}t^{v a_i}\right)
\]
every exponent belongs to $\sg{a,d}$. Hence every nonnegative integer
greater than $\delta$ belongs to $\sg{a,d}$. As all entries exceed
one, $1\notin\sg{a,d}$, so $\delta\ge1$. This proves the assertion.
\end{proof}

\begin{remark}\label{rem:prz}
For the polynomial in \eqref{eq:cyclo}, when $\rho\ge2$ the stronger
positivity statement including $m=\delta$ follows from
\cite[Lemma~4.1]{PrzHodge}, since $\deg Q>\rho$. The strict range
$m>\delta$ in Lemma~\ref{lem:coeff} suffices here and includes
$\rho=1$. In the latter case equality in Proposition~\ref{prop:regular}
can occur. For instance, for the pair $(uv;u,v)$ with $u,v>1$ coprime
we have $F(u,v)=uv-u-v$.
\end{remark}

\section{From \texorpdfstring{$h$}{h}-regular pairs to regular pairs}
\label{sec:reduction}

The following statement allows us to use induction on $h$ without
fixing the codimension.

\begin{theorem}\label{thm:both}
Let $(d;a)$ be an $h$-regular pair. Suppose that $\EE(d;a)$ is
nonempty and that no entry of either list divides $h$. Then
\begin{equation}\label{eq:both}
                        \delta(d;a)\ge F^h(a,d).
\end{equation}
\end{theorem}

\subsection{Three operations at a prime}

Fix a prime $p\mid h$. In this subsection we abbreviate
\[
 D_p=d(p),\quad A_p=a(p),\quad
 D_0=(d_j)_{j\notin J_p},\quad A_0=(a_i)_{i\notin I_p}.
\]
Here $D_0,A_0$ denote the complementary lists for the chosen $p$.
For a list $W$, write $pW$ for the list obtained by multiplying its
entries by $p$. If every entry is divisible by $p$, define $W/p$
by componentwise division. Recall that $B_p=\delta(D_0;A_0)$. We write
\[
 w(q)=s(q)-r(q),\qquad \delta=\delta(d;a),\qquad T=\sg{a,d},
\]
and use primes for the corresponding quantities of a new pair $(d';a')$.

The first two operations are the restriction and contraction used in
\cite[Section~4]{PST} and \cite[Lemmas~2.13 and 4.10]{Passantino}.
We record the changes in the deficient integers.

\begin{lemma}\label{lem:two}
Let $(d;a)$ be $h$-regular. Each of the following pairs is
$h/p$-regular and satisfies $pT'\subseteq T$.
\begin{enumerate}
\item For $(d';a')=(D_p/p;A_p/p)$, we have
\begin{equation}\label{eq:restrict}
            w'(q)=w(pq),\qquad \delta=p\delta'+B_p .
\end{equation}
\item For $(d';a')=(D_p/p\sqcup D_0;A_p/p\sqcup A_0)$, we have
\begin{equation}\label{eq:contract}
 w'(q)=
 \begin{cases}
 w(q),&p\nmid q,\\
 w(pq),&p\mid q,
 \end{cases}
 \qquad \delta=p\delta'-(p-1)B_p .
\end{equation}
\end{enumerate}
If no entry of $(d;a)$ divides $h$, no entry of either new pair
divides $h/p$.
\end{lemma}

\begin{proof}
In (1) the entries divisible by $q$ after division correspond
exactly to the original entries divisible by $pq$. In (2) division
by $p$ does not change divisibility by $q$ if $p\nmid q$, and if
$p\mid q$ the same calculation as in (1) applies. If $q\nmid h/p$,
then $pq\nmid h$, and in the branch $p\nmid q$ we also have $q\nmid h$.
This proves the regularity assertions. The amplitude formulas follow
from $\delta=\delta(D_p;A_p)+B_p$. For each new entry $y$, the integer
$py$ is an original entry or $p$ times an original entry. This proves
the inclusion and the last assertion.
\end{proof}

Suppose now that every deficient integer has $p$-adic valuation one.
In this case the second operation in Lemma~\ref{lem:two} removes all
deficiencies. Also, if $B_p<0$, the first operation gives
$p\delta'>\delta$. The following operation handles precisely this case.

\begin{lemma}\label{lem:exchange}
Assume that $(d;a)$ is $h$-regular and that $v_p(q)=1$ for every
$q\in\EE(d;a)$. Set
\begin{equation}\label{eq:exchange}
 \begin{aligned}
 d'&=D_p\sqcup pD_0\sqcup A_0,\\
 a'&=A_p\sqcup pA_0\sqcup D_0 .
 \end{aligned}
\end{equation}
Then $(d';a')$ is $h/p$-regular and
\begin{equation}\label{eq:move}
                    \EE(d';a')=\{q/p:q\in\EE(d;a)\}.
\end{equation}
Moreover,
\begin{equation}\label{eq:exchange-delta}
               \delta'=\delta+(p-2)B_p,\qquad T'=T .
\end{equation}
If no original entry divides $h$, no new entry divides $h/p$.
\end{lemma}

\begin{proof}
For $q\ge1$, the contribution of $(D_0;A_0)$ to $w(q)$ is
\[
 w_0(q):=|J_q\setminus J_p|-|I_q\setminus I_p|
 =\begin{cases}
    w(q)-w(pq),&p\nmid q,\\
    0,&p\mid q.
  \end{cases}
\]
Since $q\mid px$ if and only if $q/\gcd(p,q)\mid x$, the three
pairs $(D_p;A_p)$, $(pD_0;pA_0)$ and $(A_0;D_0)$ in
\eqref{eq:exchange} give
\[
 w'(q)=\bigl(w(q)-w_0(q)\bigr)
       +w_0\!\left(\frac{q}{\gcd(p,q)}\right)-w_0(q).
\]
Thus for $u\ge1$ with $p\nmid u$ we obtain
\begin{equation}\label{eq:counts}
 \begin{aligned}
  w'(u)    &=w(u)-w_0(u)=w(pu),\\
  w'(pu)   &=w(pu)+w_0(u)=w(u),\\
  w'(p^ku) &=w(p^ku)+w_0(p^{k-1}u)=w(p^ku) \qquad(k\ge2).
 \end{aligned}
\end{equation}
By hypothesis, $w(q)<0$ implies $v_p(q)=1$. Hence \eqref{eq:counts}
gives
\[
 \EE(d';a')=\{u\ge1:p\nmid u,\ w(pu)<0\}
           =\{q/p:q\in\EE(d;a)\}.
\]
This proves \eqref{eq:move}. Since $q\mid h$ for every
$q\in\EE(d;a)$, each $q/p$ divides $h/p$. Thus $(d';a')$ is
$h/p$-regular by Lemma~\ref{lem:regular}. Moreover, \eqref{eq:exchange}
gives
\[
 \begin{aligned}
  \delta'&=\delta(D_p;A_p)+pB_p-B_p=\delta+(p-2)B_p,\\
  T'&=\sg{a,d,pA_0,pD_0}=\sg{a,d}=T.
 \end{aligned}
\]
Finally, each new entry $y$ belongs to $\{x,px\}$ for some original
entry $x$. If $y\mid h/p$, then $x\mid y\mid h/p\mid h$, proving
the last assertion.
\end{proof}

\subsection{Proof of the arithmetic theorems}

\begin{proof}[Proof of Theorem~\ref{thm:both}]
We induct on $h$ for all pairs satisfying the hypotheses of the
theorem. Write $\EE=\EE(d;a)$. If $(d;a)$ is regular, then
$\EE=\{1\}$, so $n\ge c$. Proposition~\ref{prop:regular} gives
\[
               \delta(d;a)\ge F(a,d)\ge F^h(a,d).
\]
This also proves the case $h=1$.

We may thus choose $g>1$ with $g\in\EE$ and a prime $p\mid g$.
By Lemma~\ref{lem:regular}, $p\mid h$. We distinguish three cases.

\smallskip
\noindent\textbf{Case I.} $B_p\ge0$.

Apply Lemma~\ref{lem:two}(1). Since $w'(g/p)=w(g)<0$, the new
pair has a deficient integer. By induction and \eqref{eq:lift},
\[
           \delta\ge p\delta'\ge pF^{h/p}(a',d')\ge F^h(a,d).
\]
Here it suffices that $g/p$ be deficient. We do not need $r(p)>s(p)$.

\smallskip
\noindent\textbf{Case II.} $B_p<0$ and there exists $q\in\EE$
with $v_p(q)\ne1$.

Apply Lemma~\ref{lem:two}(2). If $p\nmid q$, then $w'(q)=w(q)<0$.
If $p^2\mid q$, then $w'(q/p)=w(q)<0$. In either case the new pair
has a deficient integer. By \eqref{eq:contract}, induction and
\eqref{eq:lift}, we obtain
\[
           \delta\ge p\delta'\ge pF^{h/p}(a',d')\ge F^h(a,d).
\]

\smallskip
\noindent\textbf{Case III.} $B_p<0$ and $v_p(q)=1$ for every
$q\in\EE$.

Apply Lemma~\ref{lem:exchange}. By \eqref{eq:move} the new pair has
a deficient integer. Since $p\ge2$ and $B_p<0$, we have
$\delta'\le\delta$. Using $T'=T$ and $h\Z\subseteq(h/p)\Z$, we get
\[
        \delta\ge\delta'\ge F^{h/p}(a',d')
                     =F^{h/p}(a,d)\ge F^h(a,d).
\]
In this case we keep the original multiple of $h$ when applying
induction. Even if $p=2$ and the amplitude is unchanged, the
regularity index has decreased. This completes the proof.
\end{proof}

\begin{proof}[Proof of Theorem~\ref{thm:numerical}]
Delete from $d$ the degrees dividing $h$ and denote the remaining
list by $\widetilde d$. A deleted degree is divisible by no $q\nmid h$,
so $(\widetilde d;a)$ is still $h$-regular. Since $n+1>c$, the integer
$1$ is deficient for this pair. By \eqref{eq:semigroup},
$\sg{a,\widetilde d}=\sg{a}$. Theorem~\ref{thm:both} gives
\[
 \delta(d;a)\ge\delta(\widetilde d;a)
                \ge F^h(a,\widetilde d)=F^h(a).
\]
\end{proof}

\begin{example}\label{ex:exchange}
Let $h=21$ and
\[
          (d;a)=(210,14,35,10;42,105,70,2,5).
\]
Here $\EE(d;a)=\{1,3,21\}$ and $B_7=3$. Restricting to the entries
divisible by $7$ and dividing by $7$, we obtain
\[
               (30,2,5;6,15,10),\qquad h'=3.
\]
The two lists now have the same length, and neither $2$ nor $5$
belongs to $\sg{6,15,10}$. The only deficient integer is $3$ and
$B_3=-3$. Formula~\eqref{eq:exchange} gives the regular pair
\[
                   (30,6,15,10;6,15,30,2,5).
\]
Its amplitude is $3$, and its two lists together generate
$\sg{2,5}$. In particular, Case~III can occur in the proof of
Theorem~\ref{thm:numerical}, although it cannot occur at the first
step when $1$ is deficient.
\end{example}

\section{The Ambro--Kawamata conjecture for weighted complete intersections}
\label{sec:geometry}

\subsection{Weighted complete intersections}

Let $S=\C[x_0,\ldots,x_n]$, where $\deg x_i=a_i>0$, and set
$\PP=\PP(a_0,\ldots,a_n)=\Proj S$. A weighted complete intersection
of multidegree $(d_1,\ldots,d_c)$ is a subvariety
\[
 X=X_{d_1,\ldots,d_c}=\Proj R\subseteq\PP,\qquad
 R=S/(f_1,\ldots,f_c),
\]
whose homogeneous ideal is generated by a regular sequence of weighted
homogeneous polynomials $f_j$ of degrees $d_j$. We abbreviate
weighted complete intersection to WCI. The affine cone is
$C_X=\Spec R$, with vertex $o$ corresponding to $\mm=R_{>0}$.
The WCI is \emph{quasi-smooth} if $U=C_X\setminus\{o\}$ is smooth.

The space $\PP$ is \emph{well formed} if the greatest common divisor
of any $n$ of its weights is one. The subvariety $X$ is \emph{well
formed} if $\PP$ is well formed and
$\codim_X(X\cap\Sing\PP)\ge2$. For the usual definitions and properties
we refer to \cite{Fletcher,PST,PrzWell}.

\begin{lemma}\label{lem:factorial}
If $X$ is a quasi-smooth WCI of dimension at least three, then
$R$ is a normal domain and $R_{\mm}$ is a unique factorization domain.
\end{lemma}

\begin{proof}
As a complete intersection, $R$ is Cohen--Macaulay and hence satisfies
$(S_2)$. Quasi-smoothness gives $(R_1)$, since the vertex has
codimension $\dim X+1\ge4$ in $C_X$. Thus $R$ is normal by Serre's
criterion. It is a domain since the homogeneous ideal of $X$ is prime.
The local complete intersection $R_{\mm}$ is regular at every prime
of height at most three, hence factorial by
\cite[Exp.~XI, Corollary~3.14]{SGA2}.
See also \cite[proof of Lemma~3.2.2(i)]{Dolgachev}.
\end{proof}

A WCI is called an intersection with a linear cone if $d_j=a_i$ for
some $i,j$. For a general quasi-smooth WCI of dimension at least three,
Przyjalkowski and Shramov \cite[Proposition~2.9]{PSLarge} obtain a
well-formed quasi-smooth presentation with $d_j\ne a_i$ for all $i,j$.
For a fixed WCI, the equality $d_j=a_i$ need not imply that $x_i$
occurs linearly in $f_j$. We therefore use the weaker condition
\eqref{eq:minimal} below.

\begin{lemma}\label{lem:normalization}
A quasi-smooth WCI of dimension at least three is isomorphic to a
well-formed quasi-smooth WCI for which
\begin{equation}\label{eq:minimal}
                  (f_1,\ldots,f_c)\subseteq (x_0,\ldots,x_n)^2.
\end{equation}
\end{lemma}

\begin{proof}
Write $I=(f_1,\ldots,f_c)\subseteq S$. We first change the
presentation of $X$ as in the proof of \cite[Proposition~2.9]{PSLarge}.

\smallskip
\noindent\textbf{Step 1.} Projection from a coordinate point.\par\nopagebreak

Suppose that \eqref{eq:minimal} fails. After renumbering the variables
and the equations and multiplying $f_c$ by a nonzero constant, we have
\[
 d_c=a_n,\qquad f_c=x_n-G(x'),\qquad x'=(x_0,\ldots,x_{n-1}).
\]
Indeed, every monomial of weight $a_n$ divisible by $x_n$ equals
$x_n$. Put $f'_j(x')=f_j(x',G(x'))$ for $1\le j<c$ and set
\[
 X'=V(f'_1,\ldots,f'_{c-1})\subseteq\PP'=\PP(a_0,\ldots,a_{n-1}).
\]
Since $P_n=[0:\cdots:0:1]\notin X$, the projection
\begin{equation}\label{eq:projection}
 \rho\colon\PP\setminus\{P_n\}\longrightarrow\PP',
 \qquad [x':x_n]\longmapsto[x']
\end{equation}
restricts to an isomorphism $X\simeq X'$. Its inverse is
\[
 (\rho|_X)^{-1}\colon X'\longrightarrow X,\qquad
 [u_0:\cdots:u_{n-1}]\longmapsto[u_0:\cdots:u_{n-1}:G(u)].
\]
This is well defined since $G$ is weighted homogeneous of degree $a_n$.
The corresponding substitution induces a graded isomorphism
\[
 R\xrightarrow{\ \sim\ }\C[x']/(f'_1,\ldots,f'_{c-1}),
 \qquad x_i\longmapsto x_i\ (i<n),\quad x_n\longmapsto G(x').
\]
Thus the affine cones are isomorphic and
$\codim_{\PP'}X'=(n-1)-\dim X=c-1$. The $c-1$ equations therefore
form a regular sequence, and $X'$ is a quasi-smooth WCI of multidegree
$(d_1,\ldots,d_{c-1})$. Repeating \eqref{eq:projection}, we may
assume \eqref{eq:minimal}.

\smallskip
\noindent\textbf{Step 2.} Well-formedness of the ambient space.\par\nopagebreak

As in \cite[Lemma~2.3]{PSLarge}, we first divide all $a_i$ and $d_j$
by $\gcd(a_0,\ldots,a_n)$. This changes only the grading and induces
the identity on homogeneous coordinates. If $\PP$ is not well formed,
then, after renumbering, there is a prime $p$ such that
\[
                p\nmid a_0,\qquad p\mid a_i\quad(1\le i\le n).
\]
We claim that $p\mid d_j$ for all $j$. If $p\nmid d_j$, then every
monomial of $f_j$ is divisible by $x_0$. Write $f_j=x_0H$. Since $I$ is prime
and $x_0\notin I$ by \eqref{eq:minimal}, we have
\[
 H\in I\cap S_{d_j-a_0}=\sum_{k\ne j} f_k S_{d_j-a_0-d_k},
 \qquad S_l=0\quad(l<0).
\]
Thus $f_j\in(f_k:k\ne j)$, contrary to $\operatorname{ht}I=c$.

For each monomial $x_0^{u_0}\cdots x_n^{u_n}$ of $f_j$ we now have
\[
             u_0a_0\equiv d_j\equiv0\pmod p,
             \qquad\text{hence}\quad p\mid u_0.
\]
Write $f_j=F_j(x_0^p,x_1,\ldots,x_n)$ and put
\[
 \PP'=\PP(a_0,a_1/p,\ldots,a_n/p),\qquad
 X'=V(F_1,\ldots,F_c)\subseteq\PP'.
\]
In the coordinates $y_0,\ldots,y_n$ on $\PP'$ we have
\[
 \deg y_0=a_0,\qquad \deg y_i=a_i/p\quad(1\le i\le n),
 \qquad \deg F_j=d_j/p.
\]
The $p$-th Veronese isomorphism
\begin{equation}\label{eq:veronese}
 \nu_p\colon\PP\xrightarrow{\ \sim\ }\PP',
 \qquad [x_0:x_1:\cdots:x_n]\longmapsto[x_0^p:x_1:\cdots:x_n]
\end{equation}
sends $X$ isomorphically onto $X'$. Indeed, assigning degree $k$ to
$S_{pk}$ and $R_{pk}$ in the respective Veronese rings, we obtain
\[
 \begin{aligned}
 S^{(p)}&=\bigoplus_{k\ge0}S_{pk}
          =\C[x_0^p,x_1,\ldots,x_n]\simeq\C[y_0,\ldots,y_n],\\
 R^{(p)}&=\bigoplus_{k\ge0}R_{pk}
          \simeq\C[y_0,\ldots,y_n]/(F_1,\ldots,F_c).
 \end{aligned}
\]
The second isomorphism follows from
$I\cap S_{pk}=\sum_j f_jS_{pk-d_j}$ and $p\mid d_j$. Taking $\Proj$ gives
\eqref{eq:veronese} and its restriction to $X$
\cite[Section~2, after Definition~2.1]{PrzWell}. Since $\codim_{\PP'}X'=c$,
the $F_j$ form a regular sequence.

The map of affine spaces inducing \eqref{eq:veronese} is
\[
 q_p\colon\mathbb A^{n+1}\longrightarrow\mathbb A^{n+1},\qquad
 (z_0,z_1,\ldots,z_n)\longmapsto(z_0^p,z_1,\ldots,z_n).
\]
For the respective weighted actions we have
\[
 q_p(\lambda\cdot z)
 =(\lambda^{pa_0}z_0^p,\lambda^{a_1}z_1,\ldots,\lambda^{a_n}z_n)
 =\lambda^p\cdot q_p(z).
\]
On points the inverse of \eqref{eq:veronese} is given by
\[
 [y_0:y_1:\cdots:y_n]\longmapsto[\sqrt[p]{y_0}:y_1:\cdots:y_n].
\]
Indeed, for $\lambda\in\mu_p$ we have $\lambda^{a_i}=1$ for $i\ge1$,
whereas $\lambda^{a_0}$ runs through $\mu_p$. Thus the choice of
the root does not affect the point of $\PP$.

Write $f=(f_1,\ldots,f_c)$ and $F=(F_1,\ldots,F_c)$. Since
$f=F\circ q_p$, we have $q_p^{-1}(C_{X'})=C_X$. For
$y\in C_{X'}\setminus\{0\}$, take $z=(\sqrt[p]{y_0},y_1,\ldots,y_n)$
with any choice of the root. Then $z\in U$ and
\[
 c=\operatorname{rank} Df(z)
  =\operatorname{rank}\bigl(DF(y)\operatorname{diag}
      (pz_0^{p-1},1,\ldots,1)\bigr)
  \le\operatorname{rank}DF(y)\le c.
\]
Thus $X'$ is quasi-smooth, even along $y_0=0$.

If a linear term occurs in some $F_j$, we return to Step~1.
The sum of the weights decreases by $a_n$ in \eqref{eq:projection}
and by $(1-1/p)\sum_{i=1}^n a_i$ in \eqref{eq:veronese}. Hence after
finitely many steps we may assume that
$\PP$ is well formed and \eqref{eq:minimal} holds.

\smallskip
\noindent\textbf{Step 3.} Well-formedness of $X$.\par\nopagebreak

When $d_j\ne a_i$ for all $i,j$, this follows from
\cite[Theorem~2.17]{PrzWell}. We give an argument under the weaker
assumption \eqref{eq:minimal}. Put $A=R_{\mm}$ and $\mm_A=\mm A$.
By \eqref{eq:minimal},
\[
 \mm_A/\mm_A^2=\bigoplus_{i=0}^n\C\,\overline{x}_i.
\]
In particular, $x_i\notin\mm_A^2$, so $x_i$ is irreducible in $A$.
For $i\ne j$, the classes of $x_i$ and $x_j$ are linearly independent,
so $x_i$ and $x_j$ are not associates. By Lemma~\ref{lem:factorial}
they are prime. Thus no height-one prime of $A$ contains both, and
$\operatorname{ht}_A(x_i,x_j)=2$. Since $(x_i,x_j)$ is homogeneous,
every component of its zero locus on $C_X$ contains $o$. Hence
\[
             \codim_{C_X} V_{C_X}(x_i,x_j)=2\qquad(i\ne j).
\]

Consider the quotient map
\[
 \pi\colon U\longrightarrow X,\qquad
 z\longmapsto[z_0:\cdots:z_n],\qquad
 \pi^{-1}(\pi(z))=\{(\lambda^{a_i}z_i)_{i=0}^n:\lambda\in\Gm\}.
\]
For each prime $p\mid a_0\cdots a_n$, recall that
$I_p=\{i\in\wt:p\mid a_i\}$. The fixed locus of $\mu_p$ satisfies
\[
 U^{\mu_p}=\{z\in U:z_i=0\text{ for all }i\notin I_p\},
 \qquad |\wt\setminus I_p|\ge2,
\]
where the inequality follows from the well-formedness of $\PP$.
Choose distinct $i,j\notin I_p$. Then
$U^{\mu_p}\subseteq V_{C_X}(x_i,x_j)\cap U$. Since $U^{\mu_p}$ is
a union of one-dimensional orbits, whenever it is nonempty we have
\[
 \codim_X\pi(U^{\mu_p})=\codim_U U^{\mu_p}\ge2.
\]
Finally, by \cite[Lemma~2.2]{PrzWell},
\[
 X\cap\Sing\PP
 =\pi\bigl(\{z\in U:\operatorname{Stab}(z)\ne\{1\}\}\bigr)
 =\bigcup_{\substack{p\mid a_0\cdots a_n\\p\ \mathrm{prime}}}
       \pi(U^{\mu_p}).
\]
Hence $\codim_X(X\cap\Sing\PP)\ge2$, as required.
\end{proof}

\subsection{Cartier divisors and regularity}

We now relate Cartier divisors on the model of
Lemma~\ref{lem:normalization} to $h$-regularity in the sense of
Definition~\ref{def:regular}.

\begin{lemma}\label{lem:Cartier}
Let $c\ge0$ and let $X=X_{d_1,\ldots,d_c}\subseteq\PP(a_0,\ldots,a_n)$
be a well-formed quasi-smooth WCI of dimension $n-c\ge3$.
Assume that its defining equations satisfy
\[
 (f_1,\ldots,f_c)\subseteq(x_0,\ldots,x_n)^2,\qquad
 \deg x_i=a_i,\quad \deg f_j=d_j.
\]
Then the following hold.
\begin{enumerate}
\item Every invertible sheaf on $X$ is isomorphic to $\OO_X(h)$ for
some $h\in\Z$. If $\OO_X(h)$ is invertible, then the order of the
stabilizer of every $z\in U$ under the weighted $\Gm$-action divides $h$.
\item If $h\in\Z_{>0}$ and $\OO_X(h)$ is invertible, then the pair
$(d;a)=(d_1,\ldots,d_c;a_0,\ldots,a_n)$ is $h$-regular.
\item We have $\omega_X\simeq\OO_X(\delta(d;a))$. For every integer
$k$, we have $H^0(X,\OO_X(k))\simeq R_k$. In particular, if
$k\in\sg{a}$, then $H^0(X,\OO_X(k))\ne0$.
\end{enumerate}
\end{lemma}

\begin{proof}
For (1), suppose first that $c>0$. By \cite[Theorem~2.15]{PSAut}
(see also \cite[Proposition~2.3]{PST}), the group $\operatorname{Cl}(X)\simeq\Z$
is generated by the class of $\OO_X(1)$. Since
$\Pic(X)\hookrightarrow\operatorname{Cl}(X)$, every invertible sheaf
is a twist $\OO_X(h)$. For $c=0$ this follows from
\cite[Proposition~2.11]{PSAut}.

Suppose that $\OO_X(h)$ is invertible. Let $\pi\colon U\to X$ be
the quotient map and put $V=\{z\in U:\operatorname{Stab}(z)=\{1\}\}$.
By Step~3 of the proof of Lemma~\ref{lem:normalization},
$\codim_U(U\setminus V)\ge2$. For $z\in V$ we have
$\gcd(a_i:z_i\ne0)=1$, so a Laurent monomial of weight one in the
nonzero coordinates gives a local trivialization of $\pi$ near $[z]$.
Thus evaluation of homogeneous functions of weight $h$ trivializes
$\pi^*\OO_X(h)$ on $V$, with
\[
 \operatorname{ev}_{\lambda z}=\lambda^h\operatorname{ev}_z
 \qquad(\lambda\in\Gm,\ z\in V).
\]
Since $U$ is smooth, the trivialization and its inverse extend
uniquely to $U$. The same identity holds there by density. Thus for
every $z\in U$,
\[
 \operatorname{Stab}(z)=\mu_{\gcd(a_i\,:\,z_i\ne0)}
 \subseteq\{\lambda\in\Gm:\lambda^h=1\},
\]
which proves the divisibility assertion.

For (2), compare \cite[Proposition~3.6]{PST}, where $X$ is assumed
not to be an intersection with a linear cone and $\OO_X(h)$ is the
fundamental divisor. Let $q$ satisfy $r(q)>s(q)$. On the coordinate
subspace
\[
             L_q=\{x_i=0:i\notin I_q\}\subseteq\mathbb A^{n+1}
\]
every $f_j$ with $q\nmid d_j$ vanishes identically. It follows that
\[
                  \dim(C_X\cap L_q)\ge r(q)-s(q)>0.
\]
At any nonzero point of this intersection the stabilizer contains
$\mu_q$, so $q\mid h$ by (1). Lemma~\ref{lem:regular} now gives
$h$-regularity.

For (3), the adjunction formula and the identification of global
sections with the graded pieces of $R$ follow from
\cite[Theorem~2.12]{PrzWell} and \cite[Lemma~2.4]{PST}, respectively.
By \eqref{eq:minimal}, each $x_i$ is nonzero
in $R$. If $k=\sum_i u_i a_i$ with $u_i\in\Z_{\ge0}$, then the
monomial $\prod_i x_i^{u_i}$ is nonzero in $R_k$ since $R$ is a
domain.
\end{proof}

\subsection{Non-vanishing}

The next corollary implies \cite[Conjecture~3.1]{Passantino} and
allows the weaker condition \eqref{eq:minimal}.

\begin{corollary}\label{cor:twist}
Let $X$ be as in Lemma~\ref{lem:Cartier}. Let $h>0$ be an integer
such that $\OO_X(h)$ is invertible and $h>\delta(d;a)$. Then
$h\in\sg{a}$ and $H^0(X,\OO_X(h))\ne0$.
\end{corollary}

\begin{proof}
If some $a_i$ divides $h$, then $h\in\sg{a}$. Otherwise
Lemma~\ref{lem:Cartier}(2) gives an $h$-regular pair with $n\ge c$
and $a_i\nmid h$ for every $i$. Choosing one monomial in each nonzero
defining polynomial $f_j$ gives $d_j\in\sg{a}$ for every $j$. By
Theorem~\ref{thm:numerical},
\[
                      h>\delta(d;a)\ge F^h(a).
\]
Thus $h$ cannot be a missing multiple of $h$. In both cases the
assertion on sections follows from Lemma~\ref{lem:Cartier}(3).
\end{proof}

\begin{proof}[Proof of Theorem~\ref{thm:main}]
If $\dim X\le2$, the assertion follows from
\cite[Theorem~3.1]{Kawamata}. We may thus assume that $m=\dim X\ge3$.
By Lemma~\ref{lem:normalization} we choose a well-formed presentation
satisfying \eqref{eq:minimal}. In this presentation write
$X=X_{d_1,\ldots,d_c}\subseteq\PP(a_0,\ldots,a_n)$, so $n-c=m$.

By Lemma~\ref{lem:Cartier} we have $\OO_X(D)\simeq\OO_X(h)$ for some
$h\in\Z$. For sufficiently divisible $\ell>0$, the Veronese
embedding makes $\OO_X(\ell)$ very ample. Put
$L=\frac{1}{\ell}[\OO_X(\ell)]$. Since the twists add on the locus
of trivial stabilizers, whose complement has codimension at least two,
they add in $\operatorname{Cl}(X)$. Thus $L$ is ample and
$D\sim_{\mathbb Q}hL$ and $K_X\sim_{\mathbb Q}\delta(d;a)L$.
Since $D$ is nef, $h\ge0$. If $h=0$, the constant section proves
the assertion. Suppose that $h>0$.

A big divisor has positive intersection with $L^{m-1}$ by Kodaira's
lemma. Since $D-(K_X+B)$ is nef and big and $B$ is effective, we have
\[
 0<\bigl(D-(K_X+B)\bigr)\cdot L^{m-1}
    =\bigl(h-\delta(d;a)\bigr)L^m-B\cdot L^{m-1}
    \le\bigl(h-\delta(d;a)\bigr)L^m.
\]
Since $L^m>0$, we obtain $h>\delta(d;a)$. Corollary~\ref{cor:twist}
now gives $H^0(X,\OO_X(D))\ne0$.
\end{proof}

\section*{Acknowledgments}
This work was supported by the National Natural Science Foundation
of China (grant no.~12571046).

\section*{Use of AI}
The author used GPT-6.3 Astra to help complete the proof of
Theorem~\ref{thm:numerical} and takes full responsibility for the
correctness of the paper.

\end{document}